\documentclass[11pt]{article}
\usepackage{amsmath,amsthm,amssymb}
\usepackage[a4paper,tmargin=2.1cm,bmargin=2.1cm,lmargin=2.15cm,rmargin=2.15cm]{geometry}
\usepackage[english]{babel}
\usepackage{microtype}
\usepackage[hidelinks]{hyperref}
\usepackage[capitalise]{cleveref}

\newtheorem{theorem}{Theorem}[section]
\newtheorem{lemma}[theorem]{Lemma}
\newtheorem{claim}[theorem]{Claim}
\newenvironment{poc}
  {\begin{proof}[Proof of claim]}
  {\end{proof}}
\newcommand{\eps}{\varepsilon}
\newcommand{\floor}[1]{\left\lfloor #1\right\rfloor}
\newcommand{\PP}{\mathbb{P}}
\AtBeginDocument{%
  \setlength{\abovedisplayskip}{5pt plus 1pt minus 2pt}%
  \setlength{\belowdisplayskip}{5pt plus 1pt minus 2pt}}

\title{The Bollob\'as--Erd\H{o}s--Tuza conjecture is false}
\author{Zixiang Xu\thanks{School of Mathematical Sciences, Zhejiang University,
Hangzhou, China. Email: \href{mailto:zixiangxu@zju.edu.cn}{\texttt{zixiangxu@zju.edu.cn}}.}}
\date{}
\makeatletter
\renewcommand{\@maketitle}{%
  \renewcommand{\thefootnote}{\arabic{footnote}}%
  \begin{center}
    {\LARGE\@title\par}
    \vspace{.75em}
    {\large\begin{tabular}[t]{c}\@author\end{tabular}\par}
  \end{center}}
\makeatother
\hypersetup{pdfauthor={Zixiang Xu},
  pdftitle={The Bollobás–Erdős–Tuza conjecture is false}}

\begin{document}
\maketitle

\begin{abstract}
Bollob\'as, Erd\H{o}s and Tuza conjectured that every $n$-vertex graph
with independence number $\Omega(n)$ has a set of $o(n)$ vertices meeting
all its maximum independent sets. Surprisingly, the conjecture is false.
\end{abstract}

\section*{Acknowledgements}
The author has studied the Bollob\'as--Erd\H{o}s--Tuza conjecture with
several collaborators over the past few years. On December~12, 2026, he
presented some of their work~\cite{alxz,chrx,cx} at \emph{Perspectives in
Discrete Mathematics}, a conference in Hefei organized by Tuan Tran and
Thomas Karam.

That day, Chong Shangguan (Shandong University) and Guorong Gao
(Fuzhou University) independently told the author of a counterexample to
the variant concerning \emph{maximal} independent sets~\cite{maximal}.
Shangguan told him after lunch and Gao over dinner. They had found the
counterexample with the help of ChatGPT Astra. This variant is the first
question in Erd\H{o}s Problem~\href{https://www.erdosproblems.com/611}{\#611},
stated for the complement graph. As the author has never studied
Problem~\#611 systematically, he omits their construction here.

By a simple modification of their construction, it is not hard to get the
counterexample for \emph{maximum} independent sets presented in this note.
The credit for this result belongs to Shangguan and Gao, and to the AI tools. The author just tried to understand the note provided by Guorong Gao and Chong Shangguan, and modified it.

Studying this conjecture is a memorable journey. The author will present the construction at some conference in 2027.

\section{Introduction}

For a graph $G$, let $\alpha(G)$ denote its independence number. A
\emph{hitting set} of $G$ is a set of vertices meeting every maximum
independent set of $G$. Denote the minimum size of a hitting set by $h(G)$.
Equivalently, $h(G)$ is the least number of vertices whose deletion
decreases $\alpha(G)$.

In the early 1990s, Bollob\'as, Erd\H{o}s and Tuza~\cite{alon,erdos}
conjectured that if $G$ is an $n$-vertex graph with $\alpha(G)=\Omega(n)$,
then $h(G)=o(n)$. By Hajnal's lemma~\cite{hajnal}, if $\alpha(G)>\frac{n}{2}$,
then all maximum independent sets have a vertex in common. When
$\alpha(G)=\frac{n}{2}$, Dong and Wu~\cite{dw} showed that $h(G)\le 2$.
For regular graphs, Alon~\cite{alon} (see also~\cite{afkk}) proved that
$h(G)=O_{\eps}(\sqrt{n\log n})$ whenever
$\alpha(G)\ge(\frac{1}{4}+\eps)n$ for fixed $\eps>0$.

For graphs with $\alpha(G)=\Omega(n)$, Cheng, Huang, Rong and Xu~\cite{chrx}
proved that $h(G)=O(\frac{n}{\log n})$ for even-hole-free graphs and disk
graphs, and $h(G)=O(\sqrt n)$ for circle graphs. An even-hole-free graph
contains no induced even cycle of length at least four. Does it suffice to
forbid just an induced $C_4$? Cheng and Xu~\cite{cx} answered this question
in the affirmative. More generally, they proved the conjecture for graphs
with no induced $K_{s,t}$ for fixed $s,t$.

Hajebi, Li and Spirkl~\cite{hls} bounded $h(G)$ in terms of the clique
number for $P_5$-free graphs. Ai, Liu, Xu and Zhou~\cite{alxz} obtained a
polynomial bound in the clique number for graphs of bounded induced
matching number.

In the other direction, Alon~\cite{alon} constructed graphs with
$\alpha(G)>\frac{n}{4}$ and $h(G)=\Omega(\sqrt n)$. For every fixed
$0<c<\frac{1}{2}$, Davis and OpenAI Codex~\cite{davis} constructed graphs
with $\alpha(G)\ge cn$ and $h(G)=\Omega(\frac{n}{(\log n)^{75}})$.
Our main result disproves the conjecture.

\begin{theorem}\label{main}
For some $c>0$, there exists a large graph $G$ satisfy $\min\{\alpha(G),h(G)\}\ge c|V(G)|$.
\end{theorem}

\subsection*{Overview of the proof}

We first construct a graph $H$ in which deleting each vertex
independently with a fixed positive probability is very unlikely to
decrease $\alpha(H)$. We explain how to pass from random to arbitrary deletions.

Consider $q$ disjoint sets of size $|V(H)|$, which together form a
\emph{line}. Index each set by the vertices of $H$ in an independent
random order. Join two vertices in distinct sets if their indices are
adjacent in $H$. Taking the same maximum independent set of $H$ in
all $q$ sets gives $q\alpha(H)$ independent vertices.

Can we take more? Given an independent set on the line, let $X$ be
the set of indices appearing at least twice. An index in $X$ cannot
have a neighbor among the indices present, since we could take the
two in distinct sets. Hence $X$ is independent in $H$. We construct
$H$ so that only $O(\alpha(H)-|X|)$ vertices can be added individually
to $X$. This bounds the number of indices appearing just once. For
large $q$, they cannot make up for the $q(\alpha(H)-|X|)$ missing
occurrences.

Now fix the deletions. In each set the deleted indices form a uniform
subset of $V(H)$ of the prescribed size, independently across the $q$
sets. If few vertices are deleted in each set, then with high probability
the union of these subsets misses some maximum independent set of $H$.
Thus we can still take $q\alpha(H)$ vertices.

We now take many such sets, each in two layers, and partition them into
lines in many ways, using fresh random orders each time. We can arrange
that for {every} small set of deletions, {some} partition
has very few bad lines. For each line we discard, we use the second
layer of a distinct good line in place of the first layer we lost.

How can we allow all these choices without increasing the independence
number? We use Dinur's assignment tester to make the sets contributing
many vertices agree on one choice. Each discarded set contributing even
one vertex forces a distinct set elsewhere, called a \emph{guard}, to
contribute so few vertices that we lose more than we gain. We use the
same idea recursively to construct $H$.

\section{Notation and some useful tools}

Write $[n]=\{1,\ldots,n\}$. All logarithms are binary. We call the elements of $[n]$
\emph{positions}. To keep the edges for different partitions from
interfering with one another, we adapt the grids of Fischer
et al.~\cite[proof of Theorem~16]{fln} and Davis~\cite{maxd}.

\begin{lemma}\label[lemma]{grid}
For fixed $q\ge2$ and large $k$, there are $2^k$ partitions of $[n]$ into
$q$-sets, where $2^{k+1}\le n\le k^{O_q(k)}$, and maps
$c_i:[n]\to\mathbb Z_{2q}$ such that $c_i$ and $c_j$ agree at most once
on each part of partition $i$ whenever $i\ne j$.
\end{lemma}
\begin{proof}
Put $f=4qk$. Choose $2^k$ sets $A_i\in\binom{[100qf]}{f}$ with pairwise
intersections smaller than $k$. Indeed, for a random pair the probability
of failure is at most $\binom{f}{k}(100q)^{-k}\le(\frac{\mathrm e}{25})^k<4^{-k}$.

Identify $[n]$ with $\mathbb Z_{2qf}^{100qf}$ and divide $\mathbb Z_{2qf}$
into $2q$ consecutive intervals of length $f$, numbered from zero.
Let $c_i(\boldsymbol{x})$ be the index of the interval containing
$\sum_{a\in A_i}x_a$ modulo $2qf$.

Adding two in each coordinate of $A_i$ gives orbits of length $qf$.
Split each orbit into consecutive $q$-sets. At each step the $i$-th sum
increases by $2f$, so $c_i$ runs through all residues of one parity on
each part. For $j\ne i$ the $j$-th sum increases by $2|A_i\cap A_j|$
per step, hence by less than $2qk<f$ in all. Thus $c_j$ takes at most two
cyclically consecutive values, at most one of that parity.
\end{proof}

We use Dinur's assignment tester to recover a single choice from local
information. We follow the numbering of her preprint. Goldreich and
Meir~\cite{gm} filled a gap in the proof of the size bound in the
amplification step.

\begin{lemma}[{\cite[Definition~2.2 and Corollary~8.4]{dinur}}]\label[lemma]{dinur}
For a Boolean circuit of size $r\ge 2$ with a nonempty accepting set,
there is a system of two-variable constraints on its input bits and auxiliary
variables over a fixed alphabet, with at most $r(\log(2r))^{O(1)}$ variables and
constraints in total. Every accepted input extends to a satisfying assignment.
For any Boolean input and any auxiliary assignment, the fraction of violated
constraints is at least a positive absolute constant times the relative
Hamming distance of the input from the accepting set.
\end{lemma}

We call the cliques in a vertex partition \emph{slots}. We need
agreement only at positions where an independent set meets a positive
fraction of the slots.

\begin{lemma}\label[lemma]{labels}
Let $\mathcal{A}\subseteq 2^{[r]}$ be a nonempty family of choices.
Each $A\in\mathcal{A}$ prescribes a label from a fixed alphabet at each
of finitely many positions. Suppose membership in $\mathcal{A}$ and each
label can be computed by circuits of size $O(r)$. For fixed $0<\eta\le1$
and $b\ge r^5$, there is a graph whose vertices are partitioned into $b$ slots of
bounded size at each position. Its vertices can be labeled as follows.
\begin{enumerate}
\setlength{\itemsep}{0pt}
\item For each $A\in\mathcal{A}$ some independent set takes one vertex
per slot with the prescribed labels.
\item In any independent set the labels agree at each position. Moreover,
a single $A\in\mathcal{A}$ prescribes the labels at all positions
contributing at least $\eta b$ vertices.
\end{enumerate}
\end{lemma}
\begin{proof}
Choose $100r$ binary linear forms independently and uniformly. Append
their values to the indicator vector of each $A$. For any nonzero
difference the appended weight has distribution $\mathrm{Bin}(100r,\frac{1}{2})$.
By Chernoff's inequality~\cite[App.~A.1]{as} and a union bound over
the $2^r-1$ differences, we may fix a code of relative distance at
least $\frac{1}{10}$.

For each position and each attainable label there, apply \cref{dinur}
to the circuit accepting precisely the codewords prescribing this label.
Checking the appended bits, membership and the label takes $O(r^2)$ gates.
The tests share all $101r$ input bits and have disjoint sets of auxiliary
variables.

Fix one test. In each of the $b$ slots at its position, sample $k$
constraints independently and uniformly with replacement. All slots use
the same variables of this test. If the input is at relative distance
at least $\frac{1}{100}$ from acceptance, each draw rejects with probability
$\Omega(1)$ for any fixed auxiliary assignment. Summing over assignments
to the $O(r^3)$ variables and over subsets of slots, the probability that
some such assignment passes all the draws in at least $\eta b$ slots is
at most
\[
  2^{O(r^3)+b-\Omega(k\eta b)}<1
\]
for a sufficiently large constant $k$. Fix good samples separately for
each test.

In each slot put one vertex for each attainable label and each assignment
satisfying the sampled constraints for this label. Assign values only to
the variables sampled, keeping input bits Boolean. There are at most $2k$
such variables, so the slot has bounded size. Make it a clique. Join
vertices that disagree on a shared variable or give different labels at
the same position.

Given $A\in\mathcal{A}$, extend its codeword in the test for the prescribed
label at each position. The extensions agree on the input, so their
restrictions give the desired independent set. Conversely, the local
assignments in an independent set extend to a single assignment by filling
in unset variables arbitrarily. At every position contributing at least
$\eta b$ vertices, the common input is within $\frac{1}{100}$ of a codeword
prescribing the reported label. These codewords coincide since
$\frac{2}{100}<\frac{1}{10}$.
\end{proof}

A \emph{guard} is a position with a fixed color and a list of other
positions. When chosen, it forbids its color everywhere on its list.
We want to forbid all colors at discarded positions and few elsewhere.
Throughout, put $\lambda=q^{-1000}$ for the current $q$.

\begin{lemma}\label[lemma]{cover}
Let $q$ be sufficiently large and $n\ge q^{2000}$. Given at most $n$
partitions of $[n]$ into parts of size at most $q$, we can designate $g$
guards, $\frac{n}{q^5}\le g\le\frac{2n}{q^5}$, and fix their colors in
$[q^5]$ and their lists so that the following holds for every partition.

Every union $S_0$ of parts with $|S_0|\le\frac{\lambda n}{4}$ extends to
a union $S$ of parts with $|S|\le\lambda n$. For each $x\in S$ and each
color we can choose a guard of that color outside $S$ listing $x$, all
these guards being distinct, so that fewer than $q^2$ colors are forbidden
at each position outside $S$.
\end{lemma}

We defer the proof. Call the positions in $S$ \emph{discarded} and
the others \emph{active}. A choice consists of a partition, a set $S$
and an assignment of guards as above. We allow $S=\varnothing$.

In both applications of \cref{labels}, $r=n^{10}$ bits and $O(r)$
gates suffice to encode and check a choice, including the additional
data below. Indeed $q^5\le n$, so we can list all triples of a position,
a color and its assigned guard. With the partitions and lists fixed,
direct comparisons and sums check validity, distinctness and all counts.
The circuit only needs to check a proposed choice.

\section{Proof of the main result}

We first construct the graph $H$ used in the overview. For an independent
set $I$ in $H$, write $R_H(I)=V(H)\setminus N_H[I]$ for the set of
vertices that can be added individually to $I$.

\begin{lemma}\label[lemma]{random}
For some $d>1$ there are graphs $H$ of arbitrarily large order $b$ with
$a=\alpha(H)$ and
\begin{equation}\label{res}
 |R_H(I)|\le d(a-|I|) \text{ for every independent set } I.
\end{equation}
Deleting vertices independently with probability $\frac{1}{d}$ lowers $a$
with probability at most $e^{-z}$, where $z=b\,2^{-(\log\log b)^2}$.
\end{lemma}
\begin{proof}
For now $b$ counts slots and the left side of~\eqref{res} counts
slots meeting $R_H(I)$. We delete whole groups of slots independently.
Each slot starts as a single vertex. Once replaced, it is marked and
never replaced again.

Start with Alon's graph~\cite[Theorem~1.3]{alon} on ordered pairs of distinct
elements of $[2\ell]$, joining pairs if one ends where the other starts.
Each vertex forms an unmarked slot. Group the pairs by their first entry.
Since the first and second entries of an independent set lie in disjoint
sets, the maximum independent sets are $A\times([2\ell]\setminus A)$ with
$|A|=\ell$. Thus $a=\ell^2>\frac{b}{4}$ and~\eqref{res} holds with
$d=4\ell^2$. At deletion rate $\frac{1}{100}$, failure requires losing
more than $\ell$ groups and has probability at most
$\binom{2\ell}{\ell}100^{-\ell}\le e^{-\ell}$.

Choose a large integer $q$ and then fix $\ell$ sufficiently large.
Increase $q$ by one after each step. Given $H$, put $n=\floor{b^{1/100}}$
and apply \cref{cover} to the partition of $[n]$ into singletons.
Place one copy of $H$ at each ordinary position and three at each guard.
Groups in distinct copies remain separate.

Initially use one copy at each ordinary position and the first two
at each guard. Discarding $S$ costs at most $2|S|$ copies. Replace
each lost copy by the third copy at a distinct active guard, possible
since $g\ge3|S|$. This keeps exactly $n+g$ copies in use. Include
these replacements in the choice. Each guard reports only the number
of copies used there and whether it is chosen, so the alphabet is fixed.

Apply \cref{labels} to all these choices with $3b$ slots per guard and
$\eta=\frac{1}{96}$, possible since $n^{50}\le b$. Identify these slots
with those of the three copies. At a guard replace each unmarked slot
by its corresponding labeled slot, keeping only vertices whose report
uses that copy. Leave the previously marked slots unchanged and ignore
their corresponding labeled slots.

The new vertices inherit their old groups and adjacencies, and we keep
all edges of the label graph among them. A report leaving a copy unused
already excludes the new vertices there by label disagreement. Join
the reporting vertex also to all previously marked vertices in that copy.
Mark every slot at every guard.

Give every group in every copy a color in $[q^5]$, to be fixed later.
Whenever a new vertex reports that its guard is chosen, join it to all groups
of the guard's fixed color at positions on its list.

There are now $(n+2g)b$ slots, counting even those emptied. The
proportion of marked slots increases by at most $\frac{3g}{n}\le\frac{6}{q^5}$
per step, so it stays below $\frac{1}{64}$ by our choice of the initial $q$.

For any choice, independent sets in the used copies lift to a single
independent set provided they avoid the forbidden colors at their
positions. Indeed, wherever a slot was replaced, use the vertex in
that slot given by \cref{labels} for this choice. In particular, $S=\varnothing$ gives $(n+g)a$
independent vertices. Hence the ratio of the independence number to the
slot count stays above $\frac{1}{5}$, since it starts above $\frac{1}{4}$
and decreases by at most $\frac{g}{n}\le\frac{2}{q^5}$ per step.

\begin{claim}
The new graph has independence number $(n+g)a$ and still satisfies~\eqref{res}
in the slot count.
\end{claim}
\begin{poc}
Let $I$ be independent in the new graph and $R$ the set of vertices
individually addable to $I$. Project each copy back to $H$ by identifying
the vertices in each replacement slot. This preserves the size and
independence of the part of $I$ in that copy. Each slot meeting $R$
projects to a slot meeting the corresponding residual set in $H$,
since slots are cliques and all old edges are inherited.

Call a guard \emph{strong} if at least $3b\eta=\frac{b}{32}$ of its
new vertices belong to $I$, and \emph{weak} otherwise. By \cref{labels}
one choice agrees with all strong guards. These are active and their
unused copies miss $I\cup R$, by label disagreement for new vertices
and the extra edges for old ones. A weak guard contributes at most
$\frac{b}{32}+\frac{3b}{64}<\frac{b}{10}$ vertices to $I$.

At each discarded position meeting $I\cup R$, pick one vertex in
this intersection. The guard assigned to the position and the color
of this vertex's group must be weak, since a strong guard would exclude
the vertex. These guards are active and distinct.

Count each weak active guard together with the discarded position
assigned to it, if any. Their total contribution to $I$ is at most
$\frac{b}{10}+a$, since a discarded guard is weak as well. At least two
copies are used at the active guard. Thus the deficit is at least
$2a-(\frac{b}{10}+a)\ge\frac{b}{10}$, which suffices
since there are at most $6b$ residual slots and $d\ge60$.

In every remaining used copy apply~\eqref{res} by projection.
Summing gives at most $d((n+g)a-|I|)$ slots meeting $R$. Together
with the lower bound this proves the claim.
\end{poc}

We now choose the group colors. Suppose that deleting groups independently
with probability $p$ in $H$ lowers $a$ with probability at most $e^{-z}$,
where $z\ge b^{1/5}$. Initially $p=\frac{1}{100}$ and $z=\ell$.
Color the groups independently and uniformly, and independently delete
each group with probability $p-q^{-3}$.

Call a position bad if some copy at that position fails to retain
$a$ independent vertices after the additional deletion of all groups
of some $q^2$ colors. For a fixed set of $q^2$
colors, each group is lost independently with probability at most
$p-q^{-3}+\frac{q^2}{q^5}=p$. Thus the positions are independently bad
with probabilities at most $3\cdot 2^{q^5}e^{-z}\le e^{-z/2}$. The
probability of more than $\frac{\lambda n}{4}$ bad positions is at most
\[
 2^ne^{-\lambda nz/8}\le e^{-\lambda nz/16}.
\]
Otherwise take the bad positions as $S_0$ in \cref{cover}. Fewer than
$q^2$ colors are forbidden at each active position. By the definition
of a bad position, every used copy still supplies $a$ independent
vertices avoiding these colors. Lifting gives $(n+g)a$ surviving
vertices. We can now fix the coloring by averaging.

It remains to check that we can iterate this argument. The deletion
probability stays above $\frac{1}{200}$ since the decreases $q^{-3}$
have small sum. For the new slot count $b'=(n+2g)b$ we have
$\floor{(b')^{1/100}}\ge\frac{1}{2}n^{1.01}\ge(q+1)^{2000}$ whenever
$n\ge q^{2000}$. Since $\lambda n^{4/5}\ge q^{600}$, the new exponent
$z'=\frac{\lambda nz}{16}$ satisfies
\[
 z'\ge(b')^{1/5}
 \enspace\text{and}\enspace
 \frac{z'}{b'}\ge\frac{1}{32q^{1000}}\frac{z}{b}.
\]
As $\log b$ grows geometrically, $q=O(\log\log b)$. Iterating
the second inequality gives $\frac{z}{b}\ge\exp(-O(q\log q))$, where
$q\log q=o((\log\log b)^2)$.

Since each slot is replaced at most once and the alphabet is fixed,
the slots have uniformly bounded size. So do the groups, each of which
has $2\ell-1$ slots. Thus the order is $\Theta(b)$ and increasing $d$
by a constant factor gives~\eqref{res} for vertices. Take $d$ large
enough that independent vertex deletion at rate $\frac{1}{d}$ touches
each group with probability at most $\frac{1}{200}$. These events are
independent over the groups. Deleting all touched groups can only
increase the failure probability. The estimate on $\frac{z}{b}$ gives
the stated bound also when $b$ counts vertices.
\end{proof}

\begin{proof}[Proof of \cref{main}]
Take $H$ as in \cref{random}. Fix a sufficiently large integer $q>d+1$
and let $b$ tend to infinity. Taking $I=\varnothing$ in~\eqref{res}
gives $b\le da<qa$.

Let $t$ be the least power of two at least $(\frac{b}{z})^2$.
By \cref{grid} there are $t$ partitions of $[n]$ into $q$-sets, where
$n\ge2t$ and
$\log n=O_q(\log t\log\log t)=o(\log b)$.
Call the parts of partition $i$ the {$i$-lines}. Fix the guards,
colors and lists in \cref{cover} once for all these partitions, as
$n\ge q^{2000}$ for large $b$.

Give each position two layers of $b$ slots. For a choice of partition $i$,
$S$ and guards as in \cref{cover}, use the first layer of each active
$i$-line. For each discarded line use the second layer of a distinct
active line, possible since $|S|\le\lambda n$. Thus we use exactly
$\frac{n}{q}$ layers in all. Assign a color in $[q^5]$ to every position,
avoiding the forbidden colors at active positions.

Include the layers and colors in the choice. Each position $x$ reports
its color, $c_i(x)$, the layers it uses and whether it is a chosen guard.
It need not report $i$, so the alphabet depends only on $q$. Apply
\cref{labels} to all choices simultaneously with slots $[2]\times[b]$
per position and $\eta=\frac{1}{4q^2}$, using $n^{50}\le b$. Keep only
vertices reporting their own layer as used. Join each vertex reporting
a chosen guard to all vertices on its list reporting the guard's fixed
color.

Independently for each partition, position and layer, index the $b$
slots by the vertices of $H$ in a uniformly random order. Consider two
slots in the same layer at distinct positions on a $j$-line. If their
indices under partition $j$ are adjacent in $H$, join all pairs of
vertices in these slots reporting their respective $c_j$ values.
When we realize a choice of $i\ne j$, at most one position on this
$j$-line reports its $c_j$ value by \cref{grid}. Thus none of the
edges added for $j$ interferes with this choice.

\begin{claim}
Every independent set has size at most $na$.
\end{claim}
\begin{poc}
Fix an independent set. Call a position strong if it contributes
at least $2b\eta=\frac{b}{2q^2}$ vertices, and weak otherwise. By
\cref{labels} there is one choice agreeing with all strong positions.

Consider a used layer of an active line. Read the indices, under
the chosen partition, of the occupied slots at the strong positions.
A repeated index has no neighbor among these indices, since we could
take occurrences at distinct positions. Thus the repeated indices form
an independent set $X$ in $H$. All other indices occur once and lie in
$R_H(X)$. By~\eqref{res} the strong positions contribute at most
\[
 q|X|+d(a-|X|)\le qa.
\]
If the line contains a weak position, we may replace $q$ by $q-1$
on both sides since $q-1>d$. We therefore save at least $a$ on
the first layer alone.

Each occupied discarded position is weak. The guard assigned to it for
its reported color must also be weak, since a strong one would exclude it.
These guards are distinct and active. Hence each active line containing
a weak position accounts for at most $2q$ weak positions, including those
charged to its guards. They contribute at most $\frac{b}{q}<a$ in total.
Summing over the $\frac{n}{q}$ used layers proves the claim.
\end{poc}

Whenever a vertex is deleted we erase its entire slot. Call an
$i$-line bad if in either layer the indices of the erased slots under
partition $i$ meet every maximum independent set of $H$.

\begin{claim}
The orders can be chosen so that for every erasure of at most
$\lambda^2nb$ slots some partition has at most $\frac{\lambda n}{4q}$
bad lines.
\end{claim}
\begin{poc}
Fix the erasures. At most $2q^2\lambda^2n\le\frac{\lambda n}{8q}$ positions
have more than $\frac{b}{2q^2}$ erasures in a layer. On a line avoiding
these positions, the erased indices in one layer are given by prefixes
of $q$ independent uniform orderings of $V(H)$, with lengths fixed by
the erasures.

In the same orderings take prefixes of independent
$\mathrm{Bin}(b,\frac{1}{q^2})$ lengths, independent of the orders.
Each prefix includes vertices independently with probability
$\frac{1}{q^2}$, so their union deletes vertices independently at rate
at most $\frac{1}{q}<\frac{1}{d}$. By Chernoff's
inequality~\cite[App.~A.1]{as}, with probability at least $\frac{1}{2}$
all random lengths dominate the fixed lengths. This event is independent
of failure for the fixed lengths. If both occur, the random prefixes
fail as well. By \cref{random} the probability of failure for the
fixed lengths is therefore at most $2e^{-z}$.

Thus each such line is bad with probability at most $4e^{-z}$.
These events are independent, even across partitions, by our choice
of orders. If all partitions fail, at least $\frac{\lambda nt}{8q}$ such
lines are bad. Summing over erasures and sets of lines gives
\[
  2^{2nb+tn/q}(4e^{-z})^{\lambda nt/(8q)}=o(1),
\]
since $\frac{tz}{b}\to\infty$ and $z\to\infty$.
\end{poc}

Fix such orders and let $G$ be the resulting graph. Given the
erasures, take the union of all bad lines in a good partition as $S_0$
in \cref{cover}. Choose the layers and colors as above. In each used
layer of an active line, take a maximum independent set of $H$ avoiding
all the erased indices and copy it to all $q$ positions. On these slots
use the vertices of the independent set given by \cref{labels} for this
single choice. The colors avoid the guard edges, and the copies avoid
all edges from the partitions. We obtain exactly
$\frac{n}{q}\cdot qa=na$ surviving vertices.

Each deleted vertex costs at most one slot. Hence $\alpha(G)=na$
and $h(G)>\lambda^2nb$. Since $b<qa$ and the $2nb$ slots have bounded
size, both quantities are linear in $|V(G)|$.
\end{proof}

\begin{proof}[Proof of \cref{cover}]
We first match the discarded positions to guards whose sets have
small union in a suitable probability space. A few other positions
may still lie on lists of too many colors. We then show how to
enlarge $S_0$ and choose the matching so as to avoid this problem.

Let $s$ be the largest power of two at most $\frac{n}{q^{10}}$. In each
color place two guards per marker in $[s]$, using distinct positions
throughout. Thus $g=2sq^5$ is in the required range. Give each position
two samples, each consisting of one uniform point of $[s]^3$ per color,
with all draws independent. Give each point mass $\frac{1}{s^2}$, so
$[s]^3$ has mass $s$. Independently of the samples, give each guard a
set in this space.
It lists the positions for which either sample in its color hits its set.
We may remove each guard from its own list at the end.

We shall show that with high probability the following holds in every
color. Given at most $\lambda n$ of the $2n$ sampled points and at most
$\lambda n$ forbidden guards, we can match the given points to distinct
allowed guards whose sets contain them and have union of mass at most
$q^{-10}s$. All probability estimates below are uniform for $n\ge q^{2000}$.

Identify $[s]$ with the binary strings of length $\log s$. At level $j$
let $p_j$ be the least power of two at least $q^{20}2^{j/20}$. From
successive bits of a marker or of the first entry of a point, read a word
of length four over $[p_j]$ at each level. Points with the same first $j$
words form a {class} of mass $v_j=s\prod_{i\le j}p_i^{-4}$.
Specifying one more word gives a child of this class. The first guard
at a marker receives the level one class of that marker.

For the second guard we adapt the stopping rule and first crossing
argument of~\cite[Sections~4.3 and~5.2]{maximal}. A {mode} chooses a
coordinate in $[4]$ and a letter in $[p_j]$ at each level $j$. There are
$a_j=\prod_{i\le j}(4p_i)$ prefixes of length $j$.
At level $j$ we shall select subsets of mass $d_j=a_j^2p_j^{20}$
from classes of mass $v_j$. Stop at the last level $h$ with $v_h\ge d_h$.
The first level exists since
$s>\frac{n}{2q^{10}}$ and $p_1=O(q^{20})$. Also $\frac{v_j}{d_j}$ is an
integer for $j\le h$, since $v_j$ and $d_j$ are powers of two.

At each marker use one further bit per level, after all the words, to
order the two halves $\{1,2\}$ and $\{3,4\}$ of the coordinates. There are
enough bits since $v_h\ge d_h\ge2^h$.
A prefix of length $j$ \emph{stops} at a marker if all its chosen letters
agree with the marker at the chosen coordinates, and these coordinates
lie in the first halves before level $j$ and in the second half at level $j$.

For each color, marker and stopping prefix of length $j$, independently
choose a uniform level $j$ class agreeing with the marker off the chosen
coordinates through level $j$. With equal probabilities declare either a
uniform subset of this class of mass $d_j$ or a uniform child of this class.
At level $h$ always use the first option. The second guard receives the
union of its declarations. The first type will allow us to match most
points in a class at little cost. The second type is kept in reserve
in case we have to match all remaining points in a child at once.

Fix a mode. At most one of its prefixes stops at any marker. If one does,
every other stopping prefix there must first differ from it in a coordinate
choice. At that level the other declaration retains the letter specified
by the mode. Hence, over all such markers together, the union of these
other declarations has mass at most $s\sum_{j\le h}\frac{1}{p_j}$.
Thus we control the full sets of the guards we use.

Fix a color and let $E$ be the markers of its forbidden second guards,
so $|E|\le\lambda n$. At level $j$ abbreviate $p_j,a_j,d_j,v_j$ to
$p,a,d,v$. For a fixed prefix, each class can be chosen by exactly
$\frac{v}{2^j}$ markers. Indeed, overwrite its chosen coordinates by the
prescribed letters and fix the $j$ half orders so that the prefix stops.
Call the class \emph{defective} for this prefix if more than half of
these markers are in $E$. We need a bound on the union over all levels,
since even a small loss at each level could accumulate.

\begin{claim}\label[claim]{defect}
For a uniform mode the expected mass of the union of defective classes
over all levels is at most $4|E|$.
\end{claim}
\begin{poc}
Take a uniform point independently of the mode. In its first entry
overwrite the chosen coordinates by the prescribed letters and set all
the order bits so that the chosen coordinates lie in the first halves.
The resulting marker is uniform. Indeed each overwritten word is uniform
independently of the chosen coordinate, which lies in either half with
equal probability.

Reveal only this marker, one word followed by its order bit at a time.
Just before bit $j$ the markers consistent with the history split into
two equal classes. For the given point and mode, the opposite
bit gives precisely the possible markers for this class and prefix.
If the class is defective, the density of $E$ in
this half exceeds $\frac{1}{2}$, hence the density in the history exceeds
$\frac{1}{4}$. The histories where this density first exceeds $\frac{1}{4}$
are disjoint and contain at most $4|E|$ markers in total. Thus the point
lies in the defective union with probability at most $\frac{4|E|}{s}$,
as desired.
\end{poc}

Fix the samples, which are distinct within each color except with
probability $O(\frac{q^5n^2}{s^3})=o(1)$. For a given prefix count only
its declarations outside $E$. A nondefective class is \emph{exceptional} if some
child is declared fewer than $\frac{v}{d}$ times, or if some set of
between $\frac{v}{dp^{13}}$ and $\frac{v}{d}$ sampled points in the
class meets fewer than $\frac{v}{d}$ first-type declarations. Call
such a child or point set a \emph{witness}. Ignore children at level $h$.

\begin{claim}\label[claim]{exception}
With high probability, for every color, $E$ and level $j$, all but at
most a fraction $\frac{1}{p}$ of the prefixes of length $j$ have exceptional
classes of total mass at most $\frac{s}{p^6}$.
\end{claim}
\begin{poc}
A nondefective class has at least $\frac{v}{2^{j+1}}$ allowed markers,
each choosing among $\frac{a}{4^j}$ classes. It thus receives in expectation
at least $\frac{2^jv}{4a}$ declarations of each available type.
By sampling without replacement, a uniform subset of mass $d$ meets
a given point witness with probability at least
$1-\exp(-\frac{1}{p^{13}})\ge\frac{1}{2p^{13}}$.
A specified child is chosen, conditional on the second type, with
probability
$p_{j+1}^{-4}\ge\frac{1}{2p^{13}}$, since $p_{j+1}\le2p$.
Thus for either witness the expected count is at least
$\frac{2^jv}{8ap^{13}}>\frac{2v}{d}$.

Failure gives more than $\frac{a}{p}$ prefixes, each with more than
$\frac{s}{vp^6}$ exceptional classes. Fix a candidate witness for each
such class before exposing the declarations. The total count is a sum
of independent indicators, one per marker and stopping prefix, since
each declaration contributes at most once. For these witnesses to certify
failure, the sum must fall below half its mean, which is at least
\[
 \frac{a}{p}\cdot\frac{s}{vp^6}\cdot\frac{2^jv}{8ap^{13}}
 =\frac{s2^j}{8p^{20}}.
\]

For each prefix record in each class whether it is unused, has a point
witness, or has a specified child witness. The union of all point
witnesses for this prefix
determines each of them, since each point determines its class. This
union contains at most $\frac{s}{v}\cdot\frac{v}{d}=\frac{s}{d}$ points.
Thus there are at most
\[
 (2+(2p)^4)^{s/v}\sum_{i\le s/d}\binom{2n}{i}
 \le 2^{O((s/d)\log d)}
\]
records per prefix, using $n\le2sq^{10}$ and $v\ge d\ge q^{20}$.
By Chernoff's inequality~\cite[App.~A.1]{as} and a union bound, the failure
probability for a fixed color, $E$ and level is at most
\[
 2^{O((sa/d)\log d)}
 \exp\bigg(-\Omega\bigg(\frac{s2^j}{p^{20}}\bigg)\bigg).
\]
Here $\frac{2^j}{p^{20}}=\Theta(q^{-400})$ and
$\frac{a\log d}{d}=\frac{\log d}{ap^{20}}=o(q^{-400})$ uniformly since
$d\le a^{22}$ and $a\ge q^{20}$. There are at most
$2^{O(q^{-990}s\log q)}$ choices of $E$, as $\lambda n\le 2q^{-990}s$.
Summing also over $q^5$ colors and $h\le\log s$ levels gives $o(1)$.
\end{poc}

Fix a color and the forbidden guards. By \cref{defect} and Markov's
inequality~\cite{as}, at least half the modes have defective union of
mass at most $8|E|$. By \cref{exception}, a fraction at most
$\sum_j\frac{1}{p_j}<\frac{1}{2}$ violate the bound $\frac{s}{p_j^6}$
on exceptional mass at some level $j$. Fix a mode satisfying both bounds.
From now on we use only declarations made by the stopping prefixes
of this mode. They correspond to distinct second guards, since the
mode stops at most once per marker.

Start with any set of at most $\lambda n$ sampled points. We maintain that
at most $\frac{s}{dp^{10}}$ remain on entering level $j$. This holds at
level one since $d_1p_1^{10}=16p_1^{32}=O(q^{640})$. In any defective or
exceptional class, or one with more than $\frac{v}{d}$ points left,
match all these points to declarations of the whole class by its
parent. Indeed, if points remain,
the parent passed all three tests. It supplied at least as many such
declarations as it had points on entry, and used only first-type
declarations. At level one use first guards instead, since $v_1>2\lambda n$
and at most $\lambda n$ are forbidden.

\pagebreak[3]
In each remaining class take a maximal matching to first-type
declarations containing the points. If at least $\frac{v}{dp^{13}}$
points were left, they would themselves be a witness and hence meet at
least $\frac{v}{d}$ declarations. Fewer than $\frac{v}{d}$ of these
can have been used, contradicting maximality. Summing over all classes leaves fewer
than $\frac{s}{dp^{13}}$ points, as required since
\[
 d_{j+1}p_{j+1}^{10}
 =16d\,\frac{p_{j+1}^{32}}{p^{20}}
 \le 2^{36}dp^{12}\le dp^{13}.
\]
At level $h$ no points remain since $v_h<d_{h+1}p_{h+1}^4\le d_hp_h^{13}$.

At level $j$ we use at most $\frac{s}{dp^{10}}$ first-type declarations,
each of mass $d$. Also, at most $\frac{s}{vp^{10}}$ classes
receive more than $\frac{v}{d}$ points each. Thus each of these two
contributions is at most $\frac{s}{p^{10}}$. Counting the defective union
only once and including the other declarations of the matched guards,
the union has mass at most
\[
 8|E|+s\sum_{j\le h}\bigg(\frac{1}{p_j}+\frac{1}{p_j^6}
      +\frac{2}{p_j^{10}}\bigg)<q^{-10}s.
\]
This proves the simultaneous matching assertion.

For the second step we condition only on the guards' sets. In
particular we do not condition on the simultaneous matching assertion,
so all samples are still independent.
Fix a partition and $S_0$. Consider every union $S$ of parts containing
$S_0$ with $|S|\le\lambda n$, together with a choice of one sample per
position in $S$. In each color match the selected points as above,
forbidding the guards in $S$. Take the first matching of the required
mass in a fixed order, using only $S$ and the selected sample values,
irrespective of their indices. If none exists, use the empty union in
that color for the following experiment.

A position outside $S$ rejects this choice if its two samples together
hit the corresponding unions in at least $q^2$ colors. For a fixed
choice, the unions each have mass
at most $q^{-10}s$ and are independent of the outside samples.
The probability that one outside sample hits at least $\frac{q^2}{2}$
colors is at most
\[
 \sum_{2i\ge q^2}\binom{q^5}{i}q^{-10i}
 \le\sum_{2i\ge q^2}q^{-5i}\le q^{-2q^2}.
\]

\begin{claim}
The probability that every choice is rejected is at most
$\PP(\mathrm{Bin}(n,q^{-q^2})>\frac{\lambda n}{2q})$.
\end{claim}
\begin{poc}
At each position $x$ in turn, keep only its first sample for choices
containing $x$. For choices omitting $x$ replace its rejection rule by
a single independent coin of bias $q^{-q^2}$, common to all these choices.
We show that each replacement can only increase the probability of failure.

Fix all randomness elsewhere. For $i=1,2$ let $A_i$ be the event that
every choice using sample $i$ at $x$ fails. This depends only on sample
$i$, and the two events have the same probability, say $a$, by our rule
for selecting a matching. If every choice omitting $x$ already fails
elsewhere, the failure probability changes from $a^2$ to $a$.

Otherwise fix one choice omitting $x$ that survives elsewhere. Let $B_i$
be the event that sample $i$ hits its unions in at least $\frac{q^2}{2}$
colors. Before replacement, failure requires $A_1\cap A_2$ and at least
one of $B_1,B_2$. We use only independence across the two samples,
pairing $A_1$ with $B_2$ and $A_2$ with $B_1$. Thus
\[
 \PP(\text{failure})\le\PP(A_1\cap B_2)+\PP(A_2\cap B_1)
 \le 2a q^{-2q^2}\le a q^{-q^2},
\]
which is exactly the failure probability after replacement. Indeed,
failure now means that $A_1$ occurs and the independent coin rejects.

Finally, if at most $\frac{\lambda n}{2q}$ coins reject, add to $S_0$
the parts containing their positions. The resulting $S$ has size at most
$\lambda n$ and no outside position rejects it.
\end{poc}

The binomial bound~\cite[App.~A.1]{as} gives a tail of at most
$(2\mathrm e q^{1001-q^2})^{\lambda n/(2q)}=2^{-\Omega(\lambda nq\log q)}$.
This sums to $o(1)$ over the $n\,2^{O(\lambda n\log q)}$ possible pairs
of a partition and $S_0$. Hence with positive probability every pair
has an unrejected choice and the simultaneous matching assertion holds.
The matched guards are distinct and outside $S$, and each active position
is listed by them in fewer than $q^2$ colors, as required.
\end{proof}

\end{document}